\documentclass[preprint,12pt]{elsarticle}
\usepackage{amsthm,amsmath,amssymb}
\usepackage[colorlinks=true,citecolor=black,linkcolor=black,urlcolor=blue]{hyperref}
\usepackage{mathtools}
\usepackage{enumitem}
\usepackage{graphicx}
\usepackage{float}
\usepackage{tikz}

\theoremstyle{plain}
\newtheorem{theorem}{Theorem}[section]
\newtheorem{lemma}[theorem]{Lemma}
\newtheorem{corollary}[theorem]{Corollary}
\newtheorem{proposition}[theorem]{Proposition}
\theoremstyle{definition}
\newtheorem{definition}[theorem]{Definition}
\newtheorem{problem}[theorem]{Problem}
\newtheoremstyle{myremark}
{3pt}   
{3pt}   
{\normalfont} 
{}      
{\bfseries} 
{.}     
{.5em}  
{}

\theoremstyle{myremark}
\newtheorem{remark}[theorem]{Remark}

\newcommand{\F}{\mathbb F}
\newcommand{\kappaqt}{\kappa}
\newcommand{\etaf}{\eta}
\newcommand{\sgnmat}{S}

\newcommand{\SeedChordDiagram}[2]{%
\begin{tikzpicture}[line cap=round,line join=round]
\draw[thick] (0,0) circle (1.42);
\foreach \i/\j/\lab in {#2}{
  \pgfmathsetmacro{\ai}{90-360*(\i-1)/#1+1.6*sin(111*(\i-1))}
  \pgfmathsetmacro{\aj}{90-360*(\j-1)/#1+1.6*sin(111*(\j-1))}
  \draw[line width=.65pt] (\ai:1.42)--(\aj:1.42);
  \fill (\ai:1.42) circle (1.15pt);
  \fill (\aj:1.42) circle (1.15pt);
  \node[font=\small] at (\ai:1.63) {$\lab$};
  \node[font=\small] at (\aj:1.63) {$\lab$};
}
\end{tikzpicture}%
}

\title{Lucas numbers as quasi-tree counts of orientable bouquets without plane partial duals}

\author{Taixu Wu$^{1}$, Qi Yan$^{1}$\footnote{Corresponding author: Qi Yan (yanq@lzu.edu.cn).}\\
\small School of Mathematics and Statistics, Lanzhou University, P. R. China\\
\small{\tt Email: wutx2023@lzu.edu.cn; yanq@lzu.edu.cn}\\
}
\hypersetup{pdfauthor={Taixu Wu, Qi Yan}}

\date{}
\journal{}

\begin{document}
\begin{frontmatter}
\begin{abstract}
We answer a problem posed by Deng, Jin and Yan
[\emph{Electron. J. Combin.} \textbf{33}(4) (2026) \#P4.47]
on the realization of Lucas numbers as the numbers of spanning
quasi-trees of orientable bouquets without plane partial duals.
We prove that the $n$th Lucas number can be realized in this way
if and only if $n=3$ or $n\ge5$. Moreover, in every admissible
case, the bouquet can be chosen with exactly $n$ edges.
Our proof uses a recursive construction and establishes a
stronger nonexistence result: no non-bipartite simple graph
has exactly seven nonsingular principal adjacency submatrices
over $\F_2$.
\end{abstract}

\end{frontmatter}

\section{Introduction}

Spanning quasi-trees extend the notion of spanning trees from plane graphs
to ribbon graphs: a spanning ribbon subgraph is a quasi-tree when it has
exactly one boundary component. We write $\kappaqt(G)$ for the number of
spanning quasi-trees of a connected ribbon graph $G$. For a plane ribbon
graph, these subgraphs are precisely its spanning trees.

We use the Lucas numbers indexed by
\[
\ell_1=1,\qquad \ell_2=3,\qquad
\ell_n=\ell_{n-1}+\ell_{n-2}\quad(n\ge3),
\]
whose first values are $1,3,4,7,11,18,29,47,\cdots$.

Merino \cite{Merino2023} related the quasi-tree counts of fan and wheel bouquets to the
Fibonacci and associated Mersenne numbers, respectively.
For $n\ge2$, Deng, Jin and Yan \cite[Theorem~17]{DengJinYanLucas}
constructed an orientable bouquet $F'_n$ with $n$ edges and
$\kappaqt(F'_n)=\ell_{n-1}$. Their Remark~18 shows that $F'_n$
has a plane partial dual. For $n\ge3$, they also constructed a
non-orientable bouquet with $n$ edges and $\ell_n$ spanning
quasi-trees \cite[Theorem~19]{DengJinYanLucas}. These constructions led them to
pose the following problem in their concluding section.

\begin{problem}[{\cite{DengJinYanLucas}}]
For each positive integer $n$, does there exist an orientable bouquet $B$
such that $\kappaqt(B)=\ell_n$ and none of the partial duals of $B$ is plane?
\end{problem}

An affirmative answer for every odd index $n\ge3$ is already implicit
in Merino's work. Indeed, his orientable wheel bouquet $W_n$ has exactly
$n$ edges and intersection graph $C_n$
\cite{Merino2023}. By
\cite[Theorem~7]{Merino2023}, its number of quasi-trees is
\[
\kappaqt(W_n)=a_n=\ell_n-1-(-1)^n,
\]
where $a_n$ is the $n$th associated Mersenne number. Thus
$\kappaqt(W_n)=\ell_n$ whenever $n\ge3$ is odd. For odd $n$, the cycle $C_n$ is non-bipartite, so it follows from
\cite[Theorem~5.4]{YanJin2022} that $W_n$ has
no plane partial dual. For even $n\ge4$, by contrast, $\kappaqt(W_n)=\ell_n-2$ and $C_n$
is bipartite, so this family does not provide the required realizations.

We complete the answer to the problem, including the even indices and
the exceptional small values. The affirmative realizations can always be
chosen with the number of edges equal to the Lucas index.

\begin{theorem}\label{thm:main}
Let $n$ be a positive integer. There exists an orientable bouquet $B$ such
that $\kappaqt(B)=\ell_n$ and $B$ has no plane partial dual if and only if
$n=3$ or  $n\ge5$.
Moreover, $B$ can be chosen with exactly $n$ edges.
\end{theorem}

Our approach uses the principal-minor criterion for orientable bouquets
\cite{DengJinYanLucas,MerinoMoffattNoble2025} and the
characterization of bouquets admitting plane partial duals
given in \cite[Theorem~5.4]{YanJin2022}.
The main new ingredients are a compatible pair of six- and seven-edge
bouquets that initiates a local chord-insertion recurrence, providing
in particular the even-indexed realizations for $n\ge6$, and an
obstruction theorem excluding $\ell_4=7$ for all non-bipartite simple
graphs, not merely circle graphs.

\section{Preliminaries}
\subsection{Ribbon graphs, chord diagrams, and partial duality}
All abstract graphs considered in this paper are finite and simple.
We denote by $P_n$, $C_n$, and $K_n$ the path, cycle, and complete
graph on $n$ vertices, respectively. For $X\subseteq V(G)$,
let $G-X$ denote the subgraph of $G$ induced by
$V(G)\setminus X$. For a vertex $x$, write $G-x$ for $G-\{x\}$.

For a graph $G$, let $A_G$
be its adjacency matrix. For $X\subseteq V(G)$, write $A_G[X]$
for the principal submatrix indexed by $X$. Unless otherwise
specified, determinants of adjacency matrices are taken over
$\F_2$. We adopt the convention $\det A_G[\varnothing]=1$.

Ribbon graphs provide an equivalent representation of graphs
cellularly embedded in closed surfaces \cite{BollobasRiordan2002}.

\begin{definition}[\cite{BollobasRiordan2002}]	
A \emph{ribbon graph} $G$ is a compact surface with boundary
represented as the union of two finite sets of topological discs,
$V(G)$ and $E(G)$, called its \emph{vertices} and \emph{edges},
respectively. These discs satisfy:
\begin{enumerate}[label=\textnormal{(\arabic*)},leftmargin=*,nosep]
\item The vertices and edges intersect in pairwise disjoint line segments.
\item Each such line segment lies on the boundary of exactly one vertex
and exactly one edge.
\item Each edge contains exactly two such line segments.
\end{enumerate}
\end{definition}

A ribbon graph is \emph{orientable} if its underlying surface is
orientable.  A connected ribbon graph is \emph{plane} if the closed surface obtained by capping each of its boundary components with a disc is a sphere. A \emph{spanning ribbon subgraph} of a ribbon graph $G$ is a
ribbon subgraph containing every vertex of $G$.
For $X\subseteq E(G)$, let $G|X$ denote the spanning ribbon subgraph of $G$ with edge set $X$.

A \emph{bouquet} is a ribbon graph with exactly one vertex.
A \emph{spanning quasi-tree} of $G$ is a spanning ribbon
subgraph with exactly one boundary component. In particular,
for a bouquet $B$, the empty edge set gives a spanning
quasi-tree, since $B|\varnothing$ consists of its unique
vertex. Every bouquet $B$ considered below is orientable; equivalently,
for every $e\in E(B)$, the ribbon subgraph $B|\{e\}$ is
homeomorphic to an annulus rather than a M\"obius band.

An orientable bouquet $B$ can be represented by a \emph{cyclic
double-occurrence word}, obtained by recording the edge labels in their
cyclic order around its unique vertex, with each label appearing exactly
twice. Its \emph{chord diagram} is obtained by placing the occurrences
on a circle in the same cyclic order and joining the two occurrences
of each label by a chord. Two edges \emph{interlace} if their four
occurrences alternate around the circle. The \emph{intersection graph}
$I(B)$ is the simple graph with vertex set $E(B)$ in which two distinct
vertices are adjacent precisely when the corresponding edges interlace.
A graph is called a \emph{circle graph} if it is the intersection graph
of a chord diagram.

Conversely, given a cyclic double-occurrence word, take a disc and mark
pairwise disjoint intervals on its boundary in the cyclic order specified
by the word. For each label, attach the two ends of a rectangular band
to the corresponding intervals so that the disc together with that band
forms an annulus. The resulting ribbon graph is an orientable bouquet.

For a ribbon graph $G$ and $X\subseteq E(G)$, the \emph{partial dual}
$G^X$ is obtained by gluing a disc to $G$ along each boundary component
of the spanning ribbon subgraph $G|X$ and then removing the interiors
of the original vertices of $G$ \cite{Chmutov2009}. The vertices of
$G^X$ correspond to the boundary components of $G|X$, while its edges
are naturally identified with those of $G$. In particular,
$G^\varnothing=G$ and $G^{E(G)}=G^*$, where $G^*$ is the geometric dual of $G$.
Partial duality preserves connectedness and orientability.

The following characterization follows from
\cite[Theorem~5.4]{YanJin2022}; the cases
$|E(B)|\le 1$ are immediate.

\begin{lemma}[\cite{YanJin2022}]\label{lem:bipcriterion}
An orientable bouquet $B$ has a plane partial dual if and
only if its intersection graph $I(B)$ is bipartite.
\end{lemma}

\subsection{Principal minors and quasi-trees}\label{sec:algebra}
Let $B$ be an orientable bouquet with edges labelled $1,\ldots,m$,
and let $I(B)$ be its intersection graph. Choose an ordering
$(a_i,b_i)$ of the two endpoints of each chord $i$. The
\emph{signed intersection matrix} \cite{Merino2023} $\sgnmat_B=(s_{ij})_{1\le i,j\le m}$
is the integer skew-symmetric matrix defined as follows. Set
$s_{ii}=0$. For $i<j$, let
\[
s_{ij}=
\begin{cases}
 1,&\text{if the cyclic order is }a_i,a_j,b_i,b_j,\\
-1,&\text{if the cyclic order is }a_i,b_j,b_i,a_j,\\
 0,&\text{if chords $i$ and $j$ do not interlace}.
\end{cases}
\]
For $i>j$, set $s_{ij}=-s_{ji}$. Since the nonzero entries
of $\sgnmat_B$ are $\pm1$ exactly for pairs of interlacing chords,
we have
\begin{equation*}\label{eq:reduction}
\sgnmat_B\pmod 2=A_{I(B)}.
\end{equation*}

For $X\subseteq E(B)$, write $\sgnmat_B[X]$ for the
principal submatrix indexed by $X$; its determinant
$\det\sgnmat_B[X]$ is called a \emph{principal minor}. Determinants of signed intersection matrices are taken over $\mathbb Z$.
Although the signed intersection matrix depends on the ordering of chord endpoints, its principal minors are independent of these choices.

The following form of the Matrix--Quasi-tree Theorem will be
used throughout \cite[Corollary~4.4 and Theorem~6.3]{MerinoMoffattNoble2025}.

\begin{theorem}[\cite{MerinoMoffattNoble2025}]\label{thm:principal}
Let $B$ be an orientable bouquet and $X\subseteq E(B)$. Then
\begin{equation*}\label{eq:principal}
\det\sgnmat_B[X]=
\begin{cases}
1,&\text{if $B|X$ is a spanning quasi-tree},\\
0,&\text{otherwise}.
\end{cases}
\end{equation*}
Consequently, if $B$ has $m$ edges, then
\begin{equation*}\label{eq:MQT}
\kappaqt(B)=\det(I_m+\sgnmat_B),
\end{equation*}
where $I_m$ is the $m\times m$ identity matrix.
\end{theorem}

\begin{definition}
For a simple graph $G$, define
\[
\etaf(G)=\bigl|\{X\subseteq V(G):\det_{\F_2}A_G[X]=1\}\bigr|.
\]
\end{definition}

In terms of the vertex-nullity interlace polynomial,
$\etaf(G)=q_N(G;1)=q(G;2,1)$
\cite{ArratiaBollobasSorkin2004}.
Indeed, this evaluation counts the subsets $X\subseteq V(G)$
for which $A_G[X]$ has full rank over $\F_2$. The following is an immediate consequence of
\cite[Theorem~4.5]{DengJinYanYan2025}.

\begin{proposition}[\cite{DengJinYanYan2025}]\label{prop:kappa-eta}
For every orientable bouquet $B$,
\[
\kappaqt(B)=\etaf(I(B)).
\]
\end{proposition}

\subsection{Principal-submatrix counts and a local recurrence}\label{sec:eta}

We first recall a standard identity relating adjacency determinants
over $\F_2$ to perfect matchings \cite{BrijderHarjuHoogeboom2012}.

\begin{lemma}[\cite{BrijderHarjuHoogeboom2012}]\label{lem:parity}
For a simple graph $H$, $\det_{\F_2}A_H$ equals the
number of perfect matchings of $H$ modulo $2$. In particular,
if $|V(H)|$ is odd, then $\det_{\F_2}A_H=0$.
\end{lemma}

We write $G_1\sqcup G_2$ for the disjoint union of graphs
$G_1$ and $G_2$. The product formula in part~(1) below is the specialization
at $(2,1)$ of \cite[Proposition~9]{ArratiaBollobasSorkin2004}.
The lower bound in part~(3) was proved, together with its equality
characterization, in
\cite[Proposition~48]{ArratiaBollobasSorkin2004Single}.
We include short proofs for completeness.

\begin{lemma}\label{lem:basic}
For simple graphs $G, G_1$ and $G_2$, the following hold:
\begin{enumerate}[label=\textnormal{(\arabic*)},leftmargin=*,nosep]
\item $\etaf(G_1\sqcup G_2)=\etaf(G_1)\etaf(G_2)$;
\item adding isolated vertices does not change $\etaf$;
\item $\etaf(G)\ge 1+|E(G)|$, with equality if and only if
$G$ is the disjoint union of a complete tripartite graph and
zero or more isolated vertices. Here the three parts are allowed
to be empty;
\item if $H$ is an induced subgraph of $G$, then
$\etaf(H)\le\etaf(G)$.
\end{enumerate}
In particular, every non-bipartite graph $G$ satisfies
$\etaf(G)\ge4$.
\end{lemma}

\begin{proof}
For (1), every vertex subset of $G_1\sqcup G_2$ splits uniquely
into a subset of $V(G_1)$ and a subset of $V(G_2)$, and its principal adjacency
matrix is block diagonal. Thus the nonsingular subsets are precisely
the unions of nonsingular subsets from $G_1$ and $G_2$, proving (1).
Since $\etaf(K_1)=1$, (2) follows from (1).
For (3), the empty set and the two endpoints of each edge induce
nonsingular principal adjacency matrices over $\F_2$, giving at least
$1+|E(G)|$ distinct subsets. Since $\etaf(G)=q_N(G;1)$, the characterization of equality
follows from \cite[Proposition~48]{ArratiaBollobasSorkin2004Single}.
For (4), every vertex subset of the induced subgraph $H$ has the same
principal adjacency matrix in $H$ as in $G$.
Finally, a non-bipartite simple graph contains an odd cycle and hence
has at least three edges, so (3) gives the last assertion.
\end{proof}

The following pendant-vertex recurrence also follows from the
pivot recurrence for the interlace polynomial
\cite[Theorem~6]{ArratiaBollobasSorkin2004}.
We give a direct proof using perfect matchings.

\begin{lemma}\label{lem:pendant}
Let $x$ be a pendant vertex of $G$, with unique neighbour $y$. Then
\begin{equation*}\label{eq:pendant}
\etaf(G)=\etaf(G-x)+\etaf(G-\{x,y\}).
\end{equation*}
\end{lemma}
\begin{proof}
Nonsingular subsets omitting $x$ contribute $\etaf(G-x)$.
A subset containing $x$ but omitting $y$ is singular, since
$x$ is isolated in the induced subgraph. Now consider a subset
$S=\{x,y\}\cup R$, where $R\subseteq V(G)\setminus\{x,y\}$.
Every perfect matching of $G[S]$ must contain the edge $xy$,
and deleting this edge gives a bijection with the perfect matchings
of $G[R]$. By Lemma~\ref{lem:parity}, $A_G[S]$ is nonsingular over
$\mathbb F_2$ if and only if $A_G[R]$ is nonsingular. Hence the
nonsingular subsets containing $x$ contribute
$\etaf(G-\{x,y\})$, proving the recurrence.
\end{proof}

For later use, we record the following values, obtained by
direct counting:
\[
\etaf(K_1)=1,\quad \etaf(K_2)=2,\quad
\etaf(P_3)=3,\quad \etaf(K_3)=4.
\]
Moreover, every path of even order has a unique perfect
matching. Hence, by Lemma~\ref{lem:parity}, its adjacency
matrix is nonsingular over $\F_2$.

\section{Lucas-number constructions}
\subsection{Explicit initial bouquets}\label{sec:seeds}

We first construct orientable bouquets for the indices
$3,5,6,7$. The bouquets $B_3$ and $B_5$ provide separate
realizations, whereas $B_6$ and $B_7$ will serve as the
initial pair for the recursive construction in
Subsection~\ref{sec:recursion}.

\begin{figure}[H]
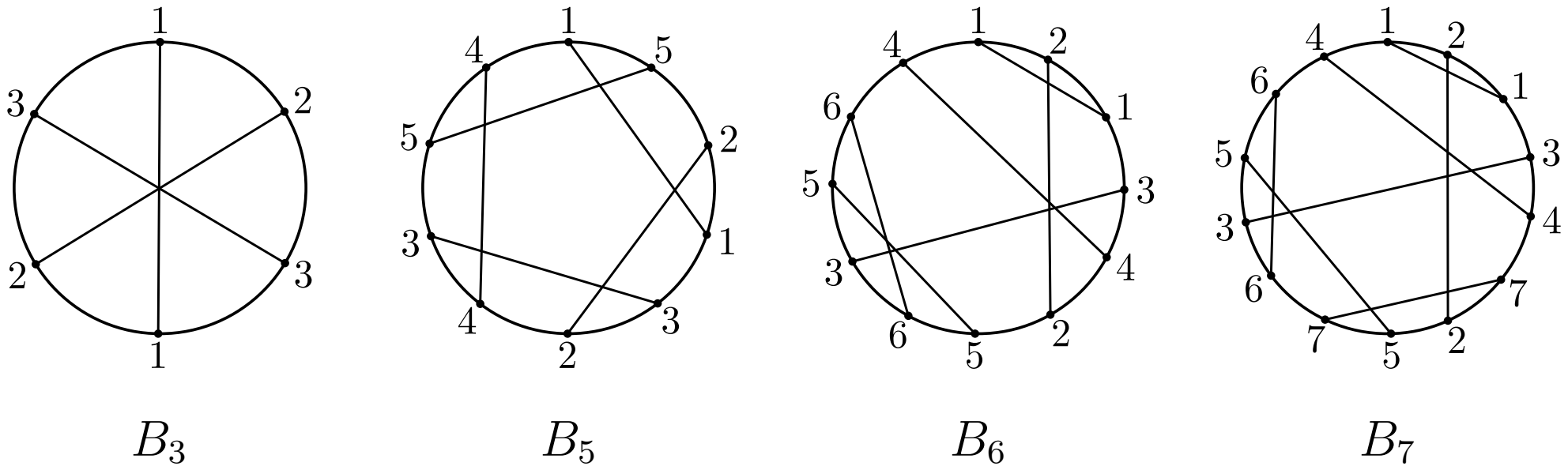

\centering
\begin{minipage}{.24\textwidth}\centering
\scalebox{.86}{\SeedChordDiagram{6}{1/4/1,2/5/2,3/6/3}}
\par\smallskip $B_3$
\end{minipage}\hfill
\begin{minipage}{.24\textwidth}\centering
\scalebox{.86}{\SeedChordDiagram{10}{1/4/1,3/6/2,5/8/3,7/10/4,2/9/5}}
\par\smallskip $B_5$
\end{minipage}\hfill
\begin{minipage}{.24\textwidth}\centering
\scalebox{.86}{\SeedChordDiagram{12}{1/3/1,2/6/2,4/9/3,5/12/4,7/10/5,8/11/6}}
\par\smallskip $B_6$
\end{minipage}\hfill
\begin{minipage}{.24\textwidth}\centering
\scalebox{.86}{\SeedChordDiagram{14}{1/3/1,2/7/2,4/11/3,5/14/4,8/12/5,10/13/6,6/9/7}}
\par\smallskip $B_7$
\end{minipage}
\caption{Chord diagrams of the four initial bouquets.}
\label{fig:seeds}
\end{figure}

Consider the following double-occurrence words:
\begin{align*}
w_3&=1\,2\,3\,1\,2\,3,\\
w_5&=1\,5\,2\,1\,3\,2\,4\,3\,5\,4,\\
w_6&=1\,2\,1\,3\,4\,2\,5\,6\,3\,5\,6\,4,\\
w_7&=1\,2\,1\,3\,4\,7\,2\,5\,7\,6\,3\,5\,6\,4.
\end{align*}
For $i\in\{3,5,6,7\}$, let $B_i$ be the orientable
bouquet represented by $w_i$, with all bands untwisted,
and let $G_i=I(B_i)$. The corresponding chord diagrams
are shown in Figure~\ref{fig:seeds}.

\begin{proposition}\label{prop:smallseeds}
The bouquets $B_3$ and $B_5$ have no plane partial dual, and
\[
\kappaqt(B_3)=4=\ell_3,\qquad
\kappaqt(B_5)=11=\ell_5.
\]
\end{proposition}

\begin{proof}
In $w_3$, every pair of labels interlaces. Thus
$G_3=K_3$ and $\etaf(G_3)=4$.

For $w_5$, the interlacing pairs are
$\{1,2\}$, $\{2,3\}$, $\{3,4\}$, $\{4,5\}$,
and $\{1,5\}$, so $G_5=C_5$.
By Lemma~\ref{lem:parity}, only vertex subsets
of even size can contribute to $\etaf(C_5)$.
The nonsingular subsets are the empty set,
the five sets $\{u,v\}$ with $uv\in E(C_5)$, and the five
four-vertex subsets, each inducing a $P_4$
with a unique perfect matching.
Therefore $\etaf(G_5)=1+5+5=11$.

Both intersection graphs are non-bipartite, so
Proposition~\ref{prop:kappa-eta} and
Lemma~\ref{lem:bipcriterion} prove the assertions.
\end{proof}

\begin{figure}[ht]
\centering
\begin{minipage}{0.45\textwidth}
\centering
\begin{tikzpicture}[scale=1.05,
    every node/.style={circle,draw,inner sep=1.7pt,font=\small}]
\node (3) at (0,0) {3};
\node (2) at (-1,0.85) {2};
\node (4) at (-1,-0.85) {4};
\node (5) at (1,0.85) {5};
\node (6) at (1,-0.85) {6};
\node (1) at (-2,1.45) {1};
\draw (1)--(2);
\draw (2)--(3)--(4)--(2);
\draw (3)--(5)--(6)--(3);
\end{tikzpicture}

\smallskip
$G_6$
\end{minipage}
\hfill
\begin{minipage}{0.45\textwidth}
\centering
\begin{tikzpicture}[scale=1.05,
    every node/.style={circle,draw,inner sep=1.7pt,font=\small}]
\node (3) at (0,0) {3};
\node (2) at (-1,0.85) {2};
\node (4) at (-1,-0.85) {4};
\node (5) at (1,0.85) {5};
\node (6) at (1,-0.85) {6};
\node (1) at (-2,1.45) {1};
\node (7) at (0,1.85) {7};
\draw (1)--(2);
\draw (2)--(3)--(4)--(2);
\draw (3)--(5)--(6)--(3);
\draw (2)--(7)--(5);
\end{tikzpicture}

\smallskip
$G_7$
\end{minipage}
\caption{The intersection graphs $G_6$ and $G_7$.}
\label{fig:seedgraphs}
\end{figure}
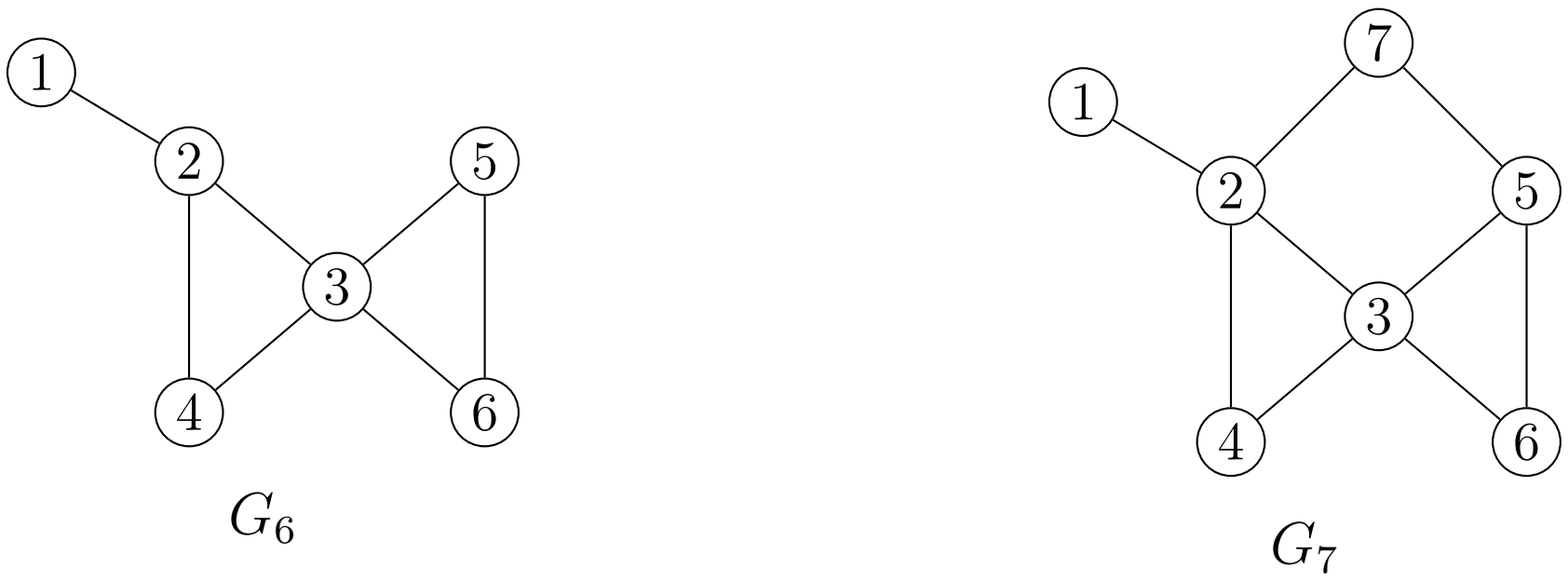

The bouquets $B_6$ and $B_7$ form the initial pair for the
recursive construction. Deleting both occurrences of $7$
from $w_7$ yields $w_6$, so
\begin{equation*}\label{eq:compatible}
B_7-7=B_6,\qquad G_7-7=G_6.
\end{equation*}
Both intersection graphs contain the triangle on
$\{2,3,4\}$; see Figure~\ref{fig:seedgraphs}.

\begin{proposition}\label{prop:largeseeds}
The bouquets $B_6$ and $B_7$ have no plane partial dual, and
\[
\kappaqt(B_6)=18=\ell_6,\qquad
\kappaqt(B_7)=29=\ell_7.
\]
\end{proposition}
\begin{proof}
Orient each chord from its first to its second occurrence in $w_7$.
The signed intersection matrix is
\[
\sgnmat_7=
\begin{pmatrix}
 0& 1& 0& 0& 0& 0& 0\\
-1& 0& 1& 1& 0& 0& 1\\
 0&-1& 0& 1& 1& 1& 0\\
 0&-1&-1& 0& 0& 0& 0\\
 0& 0&-1& 0& 0& 1&-1\\
 0& 0&-1& 0&-1& 0& 0\\
 0&-1& 0& 0& 1& 0& 0
\end{pmatrix}.
\]
The matrix $\sgnmat_6$ is its leading $6\times6$
principal submatrix.

Set $M_i=I_i+\sgnmat_i$. Partitioning $M_6$ after its
first four rows and columns gives
\[
M_6=\begin{pmatrix}P&Q\\R&D\end{pmatrix},
\qquad
D=\begin{pmatrix}1&1\\-1&1\end{pmatrix}.
\]
A direct calculation gives
\[
P-QD^{-1}R=
\begin{pmatrix}
1&1&0&0\\
-1&1&1&1\\
0&-1&2&1\\
0&-1&-1&1
\end{pmatrix},
\]
whose determinant is $9$. Since $\det D=2$, the
Schur-complement formula yields $\det M_6=18$.

Next, write
\[
M_7=
\begin{pmatrix}M_6&v\\-v^T&1\end{pmatrix},
\qquad
v=(0,1,0,0,-1,0)^T.
\]
The solution of $M_6x=v$ is
\[
x=\left(-\tfrac19,\tfrac19,\tfrac13,
\tfrac49,-\tfrac12,-\tfrac16\right)^T.
\]
Thus $v^TM_6^{-1}v=v^Tx=\frac{11}{18}$, and
\[
\det M_7=\det M_6(1+v^TM_6^{-1}v)
=18\left(1+\frac{11}{18}\right)=29.
\]
The Matrix--Quasi-tree Theorem gives the stated counts.
Both $G_6$ and $G_7$ contain the triangle on $\{2,3,4\}$
and hence are non-bipartite. By
Lemma~\ref{lem:bipcriterion}, neither bouquet has a
plane partial dual.
\end{proof}

\subsection{Recursive construction and the Lucas recurrence}\label{sec:recursion}

For $n\ge8$, obtain $w_n$ from $w_{n-1}$ by replacing
the first occurrence of $n-1$ with the block
$n,\ n-1,\ n$, leaving all other symbols unchanged.
Let $B_n$ be the orientable bouquet encoded by $w_n$,
and set $G_n=I(B_n)$. For example,
\[
w_8=1\,2\,1\,3\,4\,8\,7\,8\,2\,5\,7\,6\,3\,5\,6\,4.
\]
Each $w_n$ is a double-occurrence word on
$\{1,\ldots,n\}$, so $B_n$ has exactly $n$ edges.

\begin{lemma}\label{lem:recursive}
For every $n\ge8$, vertex $n$ is pendant in $G_n$,
with unique neighbour $n-1$. Moreover,
\[
G_n-n=G_{n-1},\qquad
G_n-\{n,n-1\}=G_{n-2}.
\]
\end{lemma}
\begin{proof}
The two occurrences of $n$ enclose only the first occurrence of
$n-1$. Thus chord $n$ interlaces precisely chord $n-1$.
Deleting $n$ recovers $w_{n-1}$, proving the first identity.
Deleting $n-1$ from $w_{n-1}$ recovers $w_{n-2}$: for $n=8$
this follows from the displayed words $w_6,w_7$, and for
$n\ge9$ from the insertion rule. The second identity follows.
\end{proof}

\begin{theorem}\label{thm:large}
For every $n\ge6$, the bouquet $B_n$ has exactly $n$ edges,
$\kappaqt(B_n)=\ell_n$, and no plane partial dual.
\end{theorem}
\begin{proof}
Proposition~\ref{prop:largeseeds} gives the initial values at $6$ and $7$.
For $n\ge8$, Proposition~\ref{prop:kappa-eta} and
Lemmas~\ref{lem:pendant} and~\ref{lem:recursive} yield
\[
\kappaqt(B_n)=\etaf(G_n)
=\etaf(G_{n-1})+\etaf(G_{n-2})
=\kappaqt(B_{n-1})+\kappaqt(B_{n-2}).
\]
The Lucas recurrence now proves the count by induction. Every $G_n$
contains the triangle on $\{2,3,4\}$, because inserting a chord never changes
an old adjacency. Lemma~\ref{lem:bipcriterion} therefore excludes plane
partial duals at every stage.
\end{proof}

\begin{remark}
For every odd $n\ge3$, Merino's wheel bouquet $W_n$
already has $\kappaqt(W_n)=\ell_n$ and no plane
partial dual \cite{Merino2023}.
Our choice of $B_7$ ensures $G_7-7=G_6$, as required
to initiate the pendant-vertex recurrence.
\end{remark}

\section{The obstruction at seven and the proof of the main theorem}
\label{sec:seven}

The lower bound in Lemma~\ref{lem:basic} excludes $\ell_1=1$
and $\ell_2=3$ under the non-bipartiteness condition.
We now exclude $\ell_4=7$ without assuming that the graph is a circle graph.

\begin{theorem}\label{thm:no-seven}
No non-bipartite simple graph $G$ satisfies $\etaf(G)=7$.
\end{theorem}
\begin{proof}
Suppose that $G$ is non-bipartite and $\etaf(G)=7$.
Choose a non-bipartite connected component $H$.
By Lemma~\ref{lem:basic}, $\etaf(H)\ge4$, and every component
containing an edge has $\etaf\ge2$. If any component other than $H$
contained an edge, the multiplicativity of $\etaf$ would give
$\etaf(G)\ge8$, a contradiction. Thus all other components are
isolated vertices. By the same lemma, removing isolated vertices
does not change $\etaf$, so we may assume that $G$ is connected.

Write $n=|V(G)|$ and $m=|E(G)|$. Since $G$ contains an odd
cycle, $m\ge3$ and $n\le m$. Also, Lemma~\ref{lem:basic} gives
$7=\etaf(G)\ge1+m$, so $m\le6$.

We first show that $G$ contains a triangle. Let $C$ be a
shortest odd cycle in $G$, and let $s$ be its length.
There is no edge joining two nonconsecutive vertices of
$C$. Otherwise, such an edge would divide $C$ into two
shorter cycles, one of which is odd, contradicting the
choice of $C$.

If $s\ge5$, then after removing any vertex of $C$, the
subgraph of $G$ on the remaining $s-1$ vertices is exactly
a path $P_{s-1}$. Since $s-1$ is even, this path has a
unique perfect matching and hence a nonsingular adjacency
matrix over $\F_2$ by Lemma~\ref{lem:parity}.
The $s$ vertex subsets obtained in this way, together
with the empty set and the $s$ sets $\{u,v\}$ with $uv\in E(C)$, are all distinct and contribute to
$\etaf(G)$. Consequently,
\[
\etaf(G)\ge1+s+s=1+2s\ge11,
\]
a contradiction. Thus $s=3$. Let $T=C$.

It remains to consider $3\le m\le6$.

\smallskip\noindent
\emph{Case 1: $m=3$ or $m=4$.}
If $m=3$, then $G=K_3$ and $\etaf(G)=4$.
If $m=4$, connectedness forces $G$ to be a triangle with one
pendant vertex $x$, whose neighbour $y$ belongs to $T$.
By Lemma~\ref{lem:pendant},
\[
\etaf(G)=\etaf(K_3)+\etaf(K_2)=4+2=6.
\]

\smallskip\noindent
\emph{Case 2: $m=5$.}
Here $n=4$ or $5$. If $n=4$, then $G=K_4-e$.
This graph has exactly two perfect matchings. By
Lemma~\ref{lem:parity}, its adjacency matrix is singular
over $\F_2$, as are all principal submatrices indexed by
an odd number of vertices. Thus the nonsingular subsets
are precisely $\varnothing$ and the sets $\{u,v\}$ with
$uv\in E(G)$. Hence $\etaf(G)=1+|E(G)|=6$.

Suppose $n=5$. Since $G$ is connected and $m=n$, it is
unicyclic, with $T$ as its unique cycle. The two vertices outside
$T$ are either both leaves attached to $T$ or form a path of
length two attached to $T$. In the first possibility, the two
leaves may share a neighbour in $T$ or have distinct neighbours.
Choose a leaf $x$ outside $T$ and let $y$ be its neighbour.
In each of the three configurations, $G-x$ is a triangle with
one pendant vertex, so Case 1 gives $\etaf(G-x)=6$.
The graph $G-\{x,y\}$ is, respectively,
$K_2\sqcup K_1$, $P_3$, or $K_3$. Their $\etaf$ values are
$2$, $3$, and $4$. The pendant-vertex recurrence therefore gives
\[
\etaf(G)\in\{6+2,\;6+3,\;6+4\}=\{8,9,10\}.
\]

\smallskip\noindent
\emph{Case 3: $m=6$.}
Since $\etaf(G)=7=m+1$, equality holds in
Lemma~\ref{lem:basic}(3). As $G$ is connected and contains a
triangle, it is a complete tripartite graph with three nonempty
parts. Let their sizes be $1\le a\le b\le c$. Then
\[
6=|E(G)|=ab+ac+bc.
\]
If $b=1$, then $a=1$ and $ab+ac+bc=1+2c$ is odd.
If $b\ge2$, then $ab+ac+bc\ge2+2+4=8$.
Both cases are impossible.

Every possible case contradicts $\etaf(G)=7$.
\end{proof}

We now complete the proof of Theorem~\ref{thm:main}.

\begin{proof}[Proof of Theorem~\ref{thm:main}]
Proposition~\ref{prop:smallseeds} provides the required
$n$-edge bouquets for $n=3,5$, and
Theorem~\ref{thm:large} provides them for every $n\ge6$.

Conversely, let $B$ be an orientable bouquet with no plane
partial dual. By Lemma~\ref{lem:bipcriterion}, its
intersection graph $I(B)$ is non-bipartite. Hence
Proposition~\ref{prop:kappa-eta} and
Lemma~\ref{lem:basic} give
\[
\kappaqt(B)=\etaf(I(B))\ge4,
\]
which excludes $\ell_1=1$ and $\ell_2=3$.
Theorem~\ref{thm:no-seven} also excludes
$\kappaqt(B)=\ell_4=7$. These exclusions hold
regardless of the number of edges of $B$.
\end{proof}

We also obtain the following consequence for simple graphs.

\begin{corollary}
Let $n$ be a positive integer.	
There exists a non-bipartite simple graph $G$
with $\etaf(G)=\ell_n$ if and only if
$n=3$ or $n\ge5$. Moreover, in every admissible case,
$G$ can be chosen as a circle graph on exactly
$n$ vertices.
\end{corollary}

\begin{proof}
Lemma~\ref{lem:basic} excludes $\ell_1$ and $\ell_2$,
while Theorem~\ref{thm:no-seven} excludes $\ell_4$.
For every remaining index, Theorem~\ref{thm:main}
provides an orientable bouquet $B$ with exactly
$n$ edges and no plane partial dual.
Then $G=I(B)$ is a non-bipartite circle graph
with $n$ vertices, and
$\etaf(G)=\kappaqt(B)=\ell_n$ by
Lemma~\ref{lem:bipcriterion} and
Proposition~\ref{prop:kappa-eta}.
\end{proof}

\section*{Acknowledgements} 
This work is supported by NSFC (No. 12471326).


\begin{thebibliography}{99}
\bibitem{ArratiaBollobasSorkin2004}
R.~Arratia, B.~Bollob\'as, G.~B.~Sorkin,
A two-variable interlace polynomial,
\emph{Combinatorica} \textbf{24} (2004), 567--584.

\bibitem{ArratiaBollobasSorkin2004Single}
R.~Arratia, B.~Bollob\'as, G.~B.~Sorkin,
The interlace polynomial of a graph,
\emph{J. Combin. Theory Ser. B} \textbf{92} (2004), 199--233.

\bibitem{BollobasRiordan2002}
B.~Bollob\'as, O.~Riordan,
A polynomial of graphs on surfaces,
\emph{Math. Ann.} \textbf{323} (2002), 81--96.

\bibitem{BrijderHarjuHoogeboom2012}
R.~Brijder, T.~Harju, H.~J.~Hoogeboom,
Pivots, determinants, and perfect matchings of graphs,
\emph{Theoret. Comput. Sci.} \textbf{454} (2012), 64--71.

\bibitem{Chmutov2009}
S.~Chmutov,
Generalized duality for graphs on surfaces and the signed
Bollob\'as-Riordan polynomial,
\emph{J. Combin. Theory Ser. B} \textbf{99} (2009), 617--638.

\bibitem{DengJinYanLucas}
Q.~Deng, X.~Jin, Q.~Yan,
The Lucas numbers as the number of spanning quasi-trees,
\emph{Electron. J. Combin.}, \textbf{33}(4) (2026), \#P4.47.

\bibitem{DengJinYanYan2025}
Q.~Deng, X.~Jin, Q.~Yan, Y.~Yan,
Matrix Quasi-tree Theorem,
arXiv:2512.00680 (2025).

\bibitem{Merino2023}
C.~Merino,
The number of quasi-trees in fans and wheels,
\emph{Electron. J. Combin.} \textbf{30}(1) (2023), \#P1.46.

\bibitem{MerinoMoffattNoble2025}
C.~Merino, I.~Moffatt,  S.~D.~Noble,
The critical group of a combinatorial map,
\emph{Combinatorial Theory} \textbf{5}(3) (2025), \#2.

\bibitem{YanJin2022}
Q.~Yan,  X.~Jin,
Partial-dual polynomials and signed intersection graphs,
\emph{Forum Math. Sigma} \textbf{10} (2022), e69.
\end{thebibliography}
\end{document}